\documentclass[11pt,a4paper]{article}
\usepackage[textwidth=166mm,textheight=252mm,centering]{geometry}
\usepackage{amsmath,amssymb,amsthm,mathtools,microtype}
\usepackage[hidelinks]{hyperref}

\theoremstyle{definition}
\newtheorem*{remark}{Remark}
\theoremstyle{plain}
\newtheorem{theorem}{Theorem}
\newcommand{\E}{\mathbb E}
\newcommand{\R}{\mathbb R}
\newcommand{\dd}{\,\mathrm d}
\newcommand{\ii}{\mathrm i}
\newcommand{\Ai}{\operatorname{Ai}}
\newcommand{\Var}{\operatorname{Var}}
\newcommand{\Cov}{\operatorname{Cov}}
\newtheorem{corollary}{Corollary}
\newcommand{\kdvaffiliation}[2]{%
  \begingroup
  \let\footnotemark\relax
  \setcounter{footnote}{#1}%
  \thanks{#2}%
  \endgroup
}

\title{Boundary singularity and renormalization for linear evolution PDEs with Brownian boundary data}

\author{%
\begin{tabular}{cc}
Andreas Chatziafratis$^{\S *}$ &
Spyridon Kamvissis$^{**\dagger}$ \\
Georgia Karali$^{*\dagger}$ &
Alexandra Stavrianidi$^{\ddagger}$
\end{tabular}%
\kdvaffiliation{1}{
Department of Mathematics,
National and Kapodistrian University of Athens,
Panepistimiopolis, 15784, Greece.
\texttt{gkarali@math.uoa.gr}.
}%
\kdvaffiliation{7}{
Mathematics Building,
University of Crete, Voutes, 700 13 Heraklion, Greece.
\texttt{kamvissis@uoc.gr}.
}%
\kdvaffiliation{2}{
Institute of Applied and Computational Mathematics,
FORTH, Greece.
}%
\kdvaffiliation{3}{%
Department of Mathematics and Statistics,
Reed College, Portland, OR 97202, USA, astavrianidi@reed.edu.
}%
\kdvaffiliation{4}{%
Waseda Research Institute for Science and Engineering,
Waseda University, Tokyo, Japan.
\texttt{a.chatziafratis@aoni.waseda.jp}.
}%
}

\begin{document}
\maketitle

\begin{abstract}
We consider the linearized non-homogeneous Korteweg--de Vries equation on the half-line with Brownian Dirichlet data. The solution of this problem admits an explicit integral formula. When the initial data and forcing vanish, the solution is a stochastic
integral against an Airy boundary kernel. This kernel gives the exact
variance of \(u_{xx}(x,t)\), which diverges as \(\sqrt3/(\pi x)\) as
\(x\downarrow0\) at each \(t>0\).
For each fixed \(x>0\), \(u_{xx}(x,t)\) converges in distribution
to \(N(0,\sqrt3/(\pi x))\) as \(t\to\infty\).
After renormalizing, the integral
\(\int_0^t u_{xx}(x,s)^2\dd s\) converges as \(x\downarrow0\) in
\(L^2(\Omega;C([0,T]))\) for every finite \(T\). At each positive time, the limit is the sum of a deterministic term and a nonzero element of the second Wiener chaos, so it is non-Gaussian.
 We also prove an expansion for the covariance of $u_{xx}$ and give a formula for the covariance of the limit. A concluding remark places this result in a broader setting by comparing how the centered time-integrated squared flux behaves for evolution equations of different spatial orders with Brownian boundary data.

\end{abstract}



\section{Introduction}

Consider the linearized Korteweg--de Vries equation on the half-line,
\begin{equation}\label{eq:pde}
 \begin{gathered}
 \dd_t u(x,t)+u_{xxx}(x,t)\dd t
   =f(x,\dd t),\qquad
 f(x,\dd t)=\sum_{n=1}^{N}\sigma_n(x)\,\dd B_n(t),\qquad x,t>0,\\
 u(x,0)=q_0(x),\qquad u(0,t)=g_0(t).
 \end{gathered}
\end{equation}
Here \(q_0\in L^1\cap L^2(0,\infty)\) is deterministic,
\(N\) is finite, and \(B_1,\ldots,B_N\) are independent standard
Brownian motions. Each real deterministic profile
\(\sigma_n\) belongs to \(L^1\cap L^2(0,\infty)\).
The prescribed boundary value is \(g_0(t)=B_t\), with \(B\) a standard
Brownian motion on the same filtered space.
If \(q_0\) is continuous at zero, compatibility at the corner
requires \(q_0(0)=g_0(0)\).

Our main result concerns the boundary behavior of the time-integrated square
of \(u_{xx}\). By linearity, the solution of the general problem is the sum of the
solution with \(g_0=0\) (driven by \(f\), initial data $q_0$) and the solution
with \(q_0=0\) and \(f=0\) (with boundary data $g_0$). Our
results concern the latter. With Brownian Dirichlet data and zero initial data and forcing,   the variance of \(u_{xx}(x,t)\) diverges as
\(\sqrt{3}/(\pi x)\) as \(x\downarrow0\). However, we prove that
\[
  \int_0^t u_{xx}(x,s)^2\,\dd s-\frac{\sqrt{3}}{\pi x}\,t
  \longrightarrow
  M(t)-\frac{9}{2\Gamma(1/3)^2}\,t^{2/3}
  \qquad\text{in }L^2(\Omega;C([0,T]))
\]
for every finite \(T\), where \(M(t) \) is an explicit double Wiener
integral and is non-Gaussian for each \(t>0\). We do this by first establishing a stochastic integral formula for our setting which provides the Airy boundary kernel 
that lets us compute the exact renormalizing quantity and identify the limiting process.
We also obtain the following covariance expansion for \(x,y,t>0\).
\begin{equation}
\begin{aligned}
 \Cov\bigl(u_{xx}(x,t),u_{xx}(y,t)\bigr)
 =\frac{3\sqrt3}{2\pi}\frac{x+y}{x^2+xy+y^2}
   -\frac{3}{\Gamma(1/3)^2t^{1/3}}+O((x^2+y^2)/t).
\end{aligned}
\end{equation}

Our stochastic integral formula is based on the analogous  deterministic formula. There have been several such.
Here we use the deterministic Dirichlet formula of Bona and Fokas \cite{BF};
see \cite{CKS} for its boundary behavior. 

Adding randomness to KdV has a history. We mention here the seminal works \cite{BD,Printems} on well-posedness of
the stochastic KdV equation on \(\R\) with deterministic initial data.
On the half-line, \cite{F} establishes well-posedness for deterministic
initial and boundary data of low regularity, in fractional-order Sobolev
spaces. 
For KdV with random data there is of course the seminal \cite{KMV} which shows well-posedness for white-noise initial data on the whole line. In the linearized case \cite{BKLO} proves a Gaussian scaling limit for the solution on the whole line under suitable assumptions on random initial data. 


Concerning related random boundary problems, \cite{BGPR} gives boundary
estimates for parabolic equations with Dirichlet white noise and \cite{KSV} proves global
well-posedness for half-line nonlinear Schr\"odinger with Brownian
Neumann noise.

\section{Stochastic integral representation}

In this section, we begin with the solution
formula of Bona and Fokas \cite[Eq.~(2.7)]{BF},  which holds in the case of deterministic  forcing
\(f(x,t)\dd t\) and compatible data \(q_0,g_0,f\), smooth enough and decaying appropriately. We will show that this formula can be extended to our stochastic setting, with Brownian boundary data and white-in-time forcing. For deterministic forcing \(f(x,t)\dd t\) and compatible data \(q_0,g_0,f\) in \eqref{eq:pde} we have
\begin{equation}\label{eq:general-utm}
 \begin{aligned}
 u(x,t)={}&\frac1{2\pi}\int_{\R} e^{\ii kx+\ii k^3t} A(k,t)\dd k\\
 &+\frac1{2\pi}\int_{\partial D^+}e^{\ii kx+\ii k^3t}
 \big[\alpha A(\alpha k,t)+\alpha^2 A(\alpha^2 k,t)
      -3k^2G_0(k,t)\big]\dd k .
 \end{aligned}
\end{equation}
Write \(\widehat w(k)=\int_0^\infty e^{-\ii kx}w(x)\dd x\) for the
half-line Fourier transform. In \eqref{eq:general-utm},
\(A(k,t)=\widehat q_0(k)+F(k,t)\), with
\(F(k,t)=\int_0^t e^{-\ii k^3s}\widehat{f(\cdot,s)}(k)\dd s\) and \(G_0(k,t)=\int_0^t e^{-\ii k^3s}g_0(s)\dd s\).
 Here \(\alpha=e^{2\pi\ii/3}\) and
\(D^+=\{\pi/3<\arg k<2\pi/3\}\). The contour \(\partial D^+\)
follows the \(2\pi/3\) ray toward the origin and the \(\pi/3\) ray
away from it.

\subsection{ Boundary term}
We denote the contribution from the term \(-3k^2G_0\) by \(\mathcal B[g_0]\). This is the whole solution for \(q_0=f=0\). In this case the corner condition is \(g_0(0)=0\).
We have
\begin{equation}\label{eq:boundary-response}
 \mathcal B[g_0](x,t)
 =-\frac3{2\pi}\int_{\partial D^+} k^2 e^{\ii kx+\ii k^3t}G_0(k,t)\dd k
 =\int_0^t P_x(t-s)g_0(s)\dd s .
\end{equation}
Here $P_x(r)=(2\pi)^{-1}\int_{\partial D^+}(-3k^2)e^{\ii kx+\ii k^3r}\dd k$. 

The factor $e^{\ii k^3(t-s)}$ has modulus one on the rays, so
exponential decay of $e^{\ii kx}$ for $x>0$ justifies interchanging
the order of integrations. 
To evaluate $P_x(r)$ we can use the Fourier representation of the
Airy function \(\Ai\) \cite[Eq.~(9.5.1)]{DLMF}:
\[
 \Ai(z)=\frac1\pi\int_0^\infty\cos(\xi^3/3+z\xi)\dd\xi
       =\frac1{2\pi}\int_{\partial D^+}e^{\ii(\xi^3/3+z\xi)}\dd\xi,
 \qquad z>0.
\]

With \(\xi=(3r)^{1/3}k\) and \(z=x/(3r)^{1/3}\), the integral without the
factor \(-3k^2\) is \((3r)^{-1/3}\Ai(z)\). In order to obtain the integrand of $P_x(r)$ we need to differentiate twice the Airy function.  The Airy equation
\(\Ai''(z)=z\Ai(z)\) \cite[Eq.~(9.2.1)]{DLMF} gives

\begin{equation}\label{eq:airy}
 P_x(r)=\frac{x}{3^{1/3}r^{4/3}}\Ai\!\left(\frac{x}{(3r)^{1/3}}\right).
\end{equation}
We also define 
\begin{equation} \label{eq:Hx}
H_x(r)=\int_0^r P_x(v)\dd v
       =3\int_{x/(3r)^{1/3}}^\infty\Ai(z)\dd z.
\end{equation}

Brownian paths are almost surely continuous and nowhere differentiable.
To use them as boundary data, we must extend \eqref{eq:boundary-response}
to \(g_0\in C([0,T])\) with \(g_0(0)=0\). The positivity and integral of the Airy
function \cite[Sec.~9.9(i) and Eq.~(9.10.11)]{DLMF} give \(P_x\ge0\)
and \(\int_0^\infty P_x(r)\dd r=1\). We can approximate $g_0$ by $g_m$ smooth, vanishing near zero. We get \(\lvert\mathcal B[g_m-g_0](x,t)\rvert\le\|g_m-g_0\|_\infty \)
uniformly in \(x>0\) and \(t\le T\). Our $\mathcal B[g_0]$ is a convolution of $g_0$ with the approximate identity $P_x(r)=x^{-3}P_1(r/x^3)$ and thus, as $x \to 0$ we get the trace $g_0$.

\subsection{Stochastic integral}
For \(q_0=g_0=0\) and forcing \(\sigma(x)\dd B_n(s)\),
the mild solution to \eqref{eq:pde} is
\[
 U(t)=\int_0^t S_D(t-s)\sigma\,\dd B_n(s) ,
\]
where \(S_D\) is the Dirichlet Airy semigroup. For a partition
\(\pi=(0=s_0<\cdots<s_m=t)\), set \(\Delta B_j=B_n(s_{j+1})-B_n(s_j)\).
The It\^o sum
\(U_\pi(t)=\sum_{j=0}^{m-1} S_D(t-s_j)\sigma\,\Delta B_j\)
converges to \(U(t)\) in \(L^2(\Omega;L^2_x)\) as the mesh tends to zero.

To compute each \(S_D(t-s_j)\sigma\) in this sum, use
\eqref{eq:general-utm} with \(A=\widehat\sigma\), \(G_0=0\), and time
\(t-s_j\). This specialization extends to \(\sigma\in L^1\cap L^2\)
by density, using Plancherel on \(\R\) and
\(\lvert\widehat\sigma(\alpha^\ell k)\rvert\le\|\sigma\|_1\) on the rays
for \(\ell=1,2\). Moving the finite sum inside the two integrals
and factoring out \(e^{\ii k^3t}\) gives
\[
\begin{aligned}
 U_\pi(x,t)
 ={}&\frac{1}{2\pi}\int_\R e^{\ii kx+\ii k^3t}F_\pi(k,t)\dd k\\
 &+\frac{1}{2\pi}\int_{\partial D^+}e^{\ii kx+\ii k^3t}
 [\alpha F_\pi(\alpha k,t)+\alpha^2F_\pi(\alpha^2 k,t)]\dd k ,
\end{aligned}
\]
where \(F_\pi(\zeta,t)=\sum_{j=0}^{m-1}e^{-\ii\zeta^3s_j}
\widehat\sigma(\zeta)\Delta B_j\). Here \(\zeta=k,\alpha k,\alpha^2k\)
have the same cube, so the time factor is the same in all three terms.

As the mesh tends to zero, \(F_\pi(\zeta,t)\) converges in \(L^2(\Omega)\)
to \(\int_0^t e^{-\ii\zeta^3s}\widehat\sigma(\zeta)\dd B_n(s)\).
On \(\R\) the phases have modulus one and \(\widehat\sigma\in L^2(\R)\).
It\^o isometry and dominated convergence therefore give convergence
in \(L^2(\Omega;L^2_k)\). Plancherel passes this limit through
the inverse Fourier transform in the first integral. On the two
rays the phases also have modulus one, and It\^o isometry bounds each
integrand in \(L^2(\Omega)\) by
\(\sqrt{t}\|\sigma\|_1e^{-\sqrt3|k|x/2}\).
This is integrable on the rays locally uniformly for \(x>0\), so the
contour integral converges in mean square on compact \(x\)-intervals.

The limit of the two integrals thus represents \(U(t)\).
Summing over the forcing profiles gives the transform
\[
 F_{\mathrm{stoch}}(k,t)=\sum_{n=1}^{N}\int_0^t
 e^{-\ii k^3s}\widehat{\sigma_n}(k)\,\dd B_n(s).
\]

\subsection{ An explicit integral formula.}
Combining the Dirichlet response \eqref{eq:boundary-response} with the forcing response and the initial
data term of \eqref{eq:general-utm} gives 
\begin{equation}\label{eq:stochastic-utm}
\begin{aligned}
u(x,t)={}&\frac{1}{2\pi}\int_\R e^{\ii kx+\ii k^3t}
  [\widehat q_0(k)+F_{\mathrm{stoch}}(k,t)]\,\dd k\\
&+\frac{1}{2\pi}\int_{\partial D^+}e^{\ii kx+\ii k^3t}
 \Big[\alpha\big(\widehat q_0(\alpha k)+F_{\mathrm{stoch}}(\alpha k,t)\big)\\
&\hspace{9.4em}+\alpha^2\big(\widehat q_0(\alpha^2 k)
     +F_{\mathrm{stoch}}(\alpha^2 k,t)\big)-3k^2G_0(k,t)\Big]\,\dd k .
\end{aligned}
\end{equation}
This representation coincides with the mild solution of \eqref{eq:pde}.

\section{Statistics with Brownian Dirichlet data}

In this section we set \(q_0=0\), \(f=0\), and \(g_0(t)=B_t\),
so only the Dirichlet term in \eqref{eq:stochastic-utm} remains. Writing
\(B_s=\int_0^s\dd B_r\) we get 

$$ u(x,t)=\int_0^t P_x(t-s)\left(\int_0^s\dd B_r\right)\dd s$$

We can apply stochastic Fubini to
\(P_x(t-s)\mathbf 1_{\{0\le r\le s\}}\), since the \(L^2\)-norm in \(r\)
is integrable in \(s\), indeed
\[
\int_0^t
  \bigl\|P_x(t-s)\mathbf 1_{\{0\le r\le s\}}\bigr\|_{L^2(0,t)}
  \dd s
= \int_0^t P_x(t-s)\sqrt{s}\,\dd s
\le \sqrt{t},
\]
using \(P_x\ge 0\) and \(\int_0^\infty P_x(v)\dd v=1\). Hence
\[
 u(x,t)=\int_0^t P_x(t-s)\left(\int_0^s\dd B_r\right)\dd s
       =\int_0^t\left(\int_r^t P_x(t-s)\dd s\right)\dd B_r
       =\int_0^t H_x(t-r)\dd B_r .
\]
Differentiating the lower endpoint in \eqref{eq:Hx} gives, for \(j=0,1,2\),
\begin{equation}\label{eq:convolution}
 \partial_x^j u(x,t)=\int_0^t h_j(x,t-r)\dd B_r,\quad
 \begin{cases}
 h_0(x,v)=H_x(v),\\
 h_1(x,v)=-3^{2/3}v^{-1/3}\Ai(x/(3v)^{1/3}),\\
 h_2(x,v)=-3^{1/3}v^{-2/3}\Ai'(x/(3v)^{1/3}).
 \end{cases}
\end{equation}

For \(x\) in a compact subinterval of \((0,\infty)\), the exponential
decay of \(\Ai\) and \(\Ai'\) at positive infinity
\cite[Eqs.~(9.7.5)--(9.7.6)]{DLMF} controls the kernels as \(v\downarrow0\).
These square-integrable bounds and It\^o isometry justify spatial
differentiation in mean square. It\^o isometry also gives
\begin{equation}\label{eq:joint-cov}
 \Cov(\partial_x^j u(x,t),\partial_y^m u(y,s))
 =\int_0^{s\wedge t}h_j(x,t-r)h_m(y,s-r)\dd r .
\end{equation}
These quantities are Gaussian, so through this covariance structure we can determine their finite-dimensional laws.

\begin{theorem}[Spatial covariance]\label{thm:variance}
Let \(q_0=0\), \(f=0\), and \(g_0(t)=B_t\). For \(x,y,t>0\),
\begin{equation}\label{eq:spatial-cov}
\begin{aligned}
 \Cov\bigl(u_{xx}(x,t),u_{xx}(y,t)\bigr)
 &=9\int_{(3t)^{-1/3}}^\infty
          \Ai'(xz)\Ai'(yz)\dd z\\
 &=\frac{3\sqrt3}{2\pi}\frac{x+y}{x^2+xy+y^2}
   -\frac{3}{\Gamma(1/3)^2t^{1/3}}+R(x,y,t),
\end{aligned}
\end{equation}
where
\[
 0\le R(x,y,t)\le \frac{\sqrt3}{12\pi}\frac{x^2+y^2}{t}.
\]
\end{theorem}

\begin{proof}
From \eqref{eq:joint-cov} we get 

\[
 \Cov\bigl(u_{xx}(x,t),u_{xx}(y,t)\bigr)
 =\int_0^t h_2(x,v)h_2(y,v)\dd v.
\]
Set \(z=(3v)^{-1/3}\). Then \(v=1/(3z^3)\), so
\(\dd v=-z^{-4}\dd z\) and
\(3^{2/3}v^{-4/3}\dd v=-9\dd z\).
The limits \(v=0,t\) become \(z=\infty,\ell=(3t)^{-1/3}\).
This gives the first equality in \eqref{eq:spatial-cov}.

To evaluate the integral over \((0,\infty)\), set
\[
 Q(z)=y^2\Ai'(xz)\Ai(yz)-x^2\Ai(xz)\Ai'(yz).
\]
The Airy equation \(\Ai''(z)=z\Ai(z)\) gives
\[
 Q'(z)=(y^3-x^3)\Ai'(xz)\Ai'(yz).
\]
We integrate from \(0\) to \(R\) and let \(R\to\infty\).
The term at infinity vanishes by Airy decay, and
\(Q(0)=(y^2-x^2)\Ai(0)\Ai'(0)\). For \(x\ne y\), this gives
\[
 9\int_0^\infty \Ai'(xz)\Ai'(yz)\dd z
 =-9\Ai(0)\Ai'(0)\frac{y^2-x^2}{y^3-x^3}
 =\frac{3\sqrt3}{2\pi}\frac{x+y}{x^2+xy+y^2}.
\]
In the above equation we used the Airy values at zero, i.e. \[
-9\Ai(0)\Ai'(0)
=\frac{3}{\Gamma(1/3)\Gamma(2/3)}
=\frac{3\sqrt{3}}{2\pi}.
\] 
\cite[Eqs.~(9.2.3), (9.2.4), and (5.5.3)]{DLMF}.
To extend the identity for the full integral to \(y=x\), fix \(x>0\)
and let \(y\to x\). The integrand converges pointwise to
\(\Ai'(xz)^2\). Since \(\Ai'(0)\le \Ai'(s)\le 0\) for \(s\ge0\),
\[
 |\Ai'(xz)\Ai'(yz)|\le |\Ai'(0)|\,|\Ai'(xz)|
 \qquad (y>0).
\]
This bound is independent of \(y\) and integrable in \(z\), since
\(\int_0^\infty |\Ai'(xz)|\dd z=\Ai(0)/x\) by Airy decay.
Dominated convergence therefore gives
\[
 9\int_0^\infty \Ai'(xz)^2\dd z
 =\lim_{y\to x}\frac{3\sqrt{3}}{2\pi}
    \frac{x+y}{x^2+xy+y^2}
 =\frac{\sqrt{3}}{\pi x}.
\]
The subtraction over \([0,\ell]\) and the remainder estimate below
apply directly at \(y=x\), where the covariance is the variance.

We now subtract the integral over \([0,\ell]\). The constant
contribution is
\[
 -9\ell\Ai'(0)^2=-\frac{3}{\Gamma(1/3)^2t^{1/3}},
 \qquad
 \Ai'(0)=-\frac{1}{3^{1/3}\Gamma(1/3)}.
\]
Since \(0\le\Ai(s)\le\Ai(0)\) and \(\Ai'(0)\le\Ai'(s)\le0\)
for \(s\ge0\), the Airy equation gives
\[
 0\le \Ai'(s)-\Ai'(0)
 =\int_0^s v\Ai(v)\dd v
 \le \frac{\Ai(0)}{2}s^2.
\]
Applying this bound gives
\[
\begin{aligned}
0 &\le \Ai'(0)^2-\Ai'(xz)\Ai'(yz)\\
  &= -\Ai'(0)\bigl[
       (\Ai'(xz)-\Ai'(0))+(\Ai'(yz)-\Ai'(0))
     \bigr]\\
  &\quad -(\Ai'(xz)-\Ai'(0))(\Ai'(yz)-\Ai'(0))\\
  &\le -\Ai'(0)\bigl[
       (\Ai'(xz)-\Ai'(0))+(\Ai'(yz)-\Ai'(0))
     \bigr]\\
  &\le -\frac{\Ai'(0)\Ai(0)}{2}(x^2+y^2)z^2.
\end{aligned}
\]
Thus the remainder satisfies
\[
\begin{aligned}
 0\le R(x,y,t)
 &=9\int_0^\ell
       \bigl(\Ai'(0)^2-\Ai'(xz)\Ai'(yz)\bigr)\dd z\\
 &\le -\frac{3\Ai'(0)\Ai(0)}{2}(x^2+y^2)\ell^3
 =\frac{\sqrt{3}}{12\pi}\frac{x^2+y^2}{t}.
\end{aligned}
\]
This proves \eqref{eq:spatial-cov}.
\end{proof}

\begin{corollary} [Variance and long-time law]
Taking \(y=x\) in \eqref{eq:spatial-cov} gives
\begin{equation}\label{eq:var}
 \Var u_{xx}(x,t)
 =\frac{\sqrt3}{\pi x}
  -\frac{3}{\Gamma(1/3)^2t^{1/3}}+O(x^2/t),
\end{equation}
with a constant independent of \(x,t>0\).
At each fixed \(t>0\), \(\Var u_{xx}(x,t)\sim\sqrt3/(\pi x)\) as
\(x\downarrow0\). At each fixed \(x>0\), \eqref{eq:var} gives convergence
of the variance as \(t\to\infty\). Since \(u_{xx}(x,t)\) is centered
Gaussian by \eqref{eq:convolution}, we obtain
\begin{equation}\label{eq:long-time}
 \Var u_{xx}(x,t)\longrightarrow\frac{\sqrt3}{\pi x},
 \qquad
 u_{xx}(x,t)\xrightarrow{\ \mathrm{law}\ }
 N\!\left(0,\frac{\sqrt3}{\pi x}\right)
 \qquad(t\to\infty).
\end{equation}
\end{corollary}

For fixed \(t>0\), convergence of \(u_{xx}(x,t)\) in \(L^2(\Omega)\)
as \(x\downarrow0\) would imply boundedness of its second moment.
Since \(u_{xx}(x,t)\) is centered, \eqref{eq:var} gives
\[
 \mathbb E[|u_{xx}(x,t)|^2]
 =\Var u_{xx}(x,t)
 \sim \frac{\sqrt3}{\pi x}\longrightarrow\infty
 \qquad(x\downarrow0).
\]

However, in the next section we will show that after centering by $\frac{\sqrt3}{\pi x}t$,  $ \int_0^t u_{xx}(x,s)^2\dd s$ converges in $L^2(\Omega, C([0,T]))$ to a non-Gaussian process.

\section{Convergence of the renormalized integrated square}
For real symmetric \(K\in L^2(\R_+^2)\), define the double Wiener integral
against the boundary Brownian motion \(B\) by
\begin{equation} \label{secondwienerchaos}
 I_2(K)=2\int_0^\infty\!\left(\int_0^{\bar{s}}K(r,\bar{s})\dd B_r\right)\dd B_{\bar{s}},
 \qquad \E|I_2(K)|^2=2\|K\|_2^2.
\end{equation}
These integrals form the second Wiener chaos. Write \(f_x(v)=h_2(x,v)\)
for \(x,v>0\) and \(f_0(v)=v^{-2/3}/\Gamma(1/3)\) for \(v>0\).
Set $f_x(v)=0$ for \(v\le0\) for all $x \geq 0$  and define
\begin{equation}\label{eq:M}
 K_{x,t}(r,\bar{s})=\int_0^t f_x(s-r)f_x(s-\bar{s})\dd s,\qquad M(t)=I_2(K_{0,t}).
\end{equation}

\begin{theorem}[Convergence of the integrated square]\label{thm:brown}
Let \(q_0=0\), \(f=0\) and \(g_0(t)=B_t\). For every finite \(T\),
\(M\) has a continuous version on \([0,T]\), and as \(x\downarrow0\),
\begin{equation}\label{eq:limit}
 \int_0^t u_{xx}(x,s)^2\dd s-\frac{\sqrt3}{\pi x}t
 \ \longrightarrow\ M(t)-\frac{9}{2\Gamma(1/3)^2}t^{2/3}
 \quad\text{in }L^2(\Omega;C([0,T])).
\end{equation}
For each \(t>0\), \(M(t)\) is non-Gaussian. If
\(Z_x(t)=\int_0^t (u_{xx}(x,s)^2-\E u_{xx}(x,s)^2)\dd s\), then
\begin{equation}\label{eq:rate}
 \E|Z_x(t)-M(t)|^2\le Cxt,\qquad x,t>0 .
\end{equation}

$M(t)$ belongs to second Wiener chaos and has explicit covariance structure.

\end{theorem}

\begin{proof}

We separate the centered square from the deterministic correction:
\begin{equation}\label{eq:brown-split}
 \int_0^t u_{xx}(x,s)^2\dd s-\frac{\sqrt3}{\pi x}t
 =Z_x(t)+D_x(t),\qquad
 D_x(t)=\int_0^t\left(\E u_{xx}(x,s)^2-\frac{\sqrt3}{\pi x}\right)\dd s .
\end{equation}

It is easy to obtain the convergence of the deterministic correction.
For fixed \(x>0\), It\^o isometry and Theorem~\ref{thm:variance} give
\begin{equation}\label{eq:brown-variance}
 \E u_{xx}(x,s)^2=\int_0^s f_x(v)^2\dd v,\qquad
 \int_0^\infty f_x(v)^2\dd v=\frac{\sqrt3}{\pi x}.
\end{equation}

Thus we have 
\begin{align*}
 \E u_{xx}(x,s)^2-\frac{\sqrt3}{\pi x}
 &=-\int_s^\infty f_x(v)^2\dd v .
\end{align*}

For \(v>0\), set \(\xi=x/(3v)^{1/3}\). On \([0,\infty)\),
\(\Ai''(\xi)=\xi\Ai(\xi)\ge0\) and \(\Ai'(\xi)\to0\) at infinity. Thus
\[
 \Ai'(0)\le \Ai'(\xi)\le0,\qquad
 -3^{1/3}\Ai'(0)=\Gamma(1/3)^{-1}.
\]
Multiplying by \(-3^{1/3}v^{-2/3}\) and using the formula for $h_2(x,v)=f_x(v)$ from \eqref{eq:convolution} yields
\begin{equation}\label{eq:brown-fdom}
 0\le f_x(v)\le f_0(v),\qquad f_x(v)\longrightarrow f_0(v)\quad(x\downarrow0).
\end{equation}

Using \eqref{eq:brown-fdom} on this tail,
\begin{align*}
 \int_s^\infty f_x(v)^2\dd v
 &\longrightarrow \int_s^\infty \frac{v^{-4/3}}{\Gamma(1/3)^2}\dd v\\
 &=\frac1{\Gamma(1/3)^2}\big[-3v^{-1/3}\big]_s^\infty
 =\frac{3}{\Gamma(1/3)^2}s^{-1/3}.
\end{align*}
The last expression also bounds the tails for all \(x>0\).
It is integrable in \(s\) at zero. Thus
$$
 -\int_0^t\frac{3}{\Gamma(1/3)^2}s^{-1/3}\dd s= -\frac{9}{2\Gamma(1/3)^2}t^{2/3}
 $$
 We get 
 \begin{equation} \label{deterministiccorrection}
 \sup_{0\le t\le T}\left|D_x(t)+\frac{9t^{2/3}}{2\Gamma(1/3)^2}\right|
 \le\int_0^T\int_s^\infty (f_0^2-f_x^2)(v)\dd v\dd s\\
 \longrightarrow0\qquad (x\downarrow0).
\end{equation}

Now we need to show the convergence of $Z_{x}(t)$ to $M(t)$ in $L^2(\Omega, C([0,T])).$

The idea is to write $Z_{x}(t)=I_2(K_{x,t})$ and show that $K_{x,t}$ converges to $K_{0,t}$ as $x \to 0.$ Then we will have that $Z_{x}(t)=I_2(K_{x,t})$ converges to $M(t)=I_2(K_{0,t})$, as desired.
\\

For \(0\le \bar{s}\le s\), let \(X_{\bar{s}}\) be the integral accumulated up to \(\bar{s}\):
\[
 X_{\bar{s}}=\int_0^{\bar{s}} f_{x}(s-r)\dd B_r
\]
At the endpoints we observe 
\begin{equation} \label{endpointequation}
 X_0=0,\qquad X_s=\int_0^{s} f_{x}(s-r)\dd B_r=u_{xx}(x,s)
\end{equation}

It\^o's formula for the square gives
\begin{align*}
 \dd(X_{\bar{s}}^2)&
             =2X_{\bar{s}}f_x(s-\bar{s})\dd B_{\bar{s}}+f_x(s-\bar{s})^2\dd \bar{s},\\
 X_{s}^2&=2\int_0^s X_{\bar{s}}f_x(s-\bar{s})\dd B_{\bar{s}}+\int_0^s f_x(s-\bar{s})^2\dd \bar{s} .
\end{align*}
By It\^o isometry, the last integral is \(\E u_{xx}(x,s)^2\). Using \eqref{endpointequation} we get 
\begin{equation}\label{eq:brown-ito-square}
 u_{xx}(x,s)^2-\E u_{xx}(x,s)^2
 =2\int_0^s\underbrace{\left(\int_0^{\bar{s}} f_x(s-r)\dd B_{r}\right)}_{X_{\bar{s}}}
                     f_{x}(s-\bar{s})\dd B_{\bar{s}}.
\end{equation}
For a real symmetric kernel \(K\), applying the It\^o isometry
first in \(\bar{s}\) and then in \(r\) to the definition of \(I_2(K)\) gives
\begin{align}
 \E |I_2(K)|^2
 &=4\int_0^\infty\E\left|\int_0^{\bar{s}} K(r,\bar{s})\dd B_r\right|^2\dd \bar{s}\notag\\
 &=4\int_0^\infty\int_0^{\bar{s}} |K(r,\bar{s})|^2\dd r\dd \bar{s}
   =2\iint_{\R_+^2}|K(r,\bar{s})|^2\dd r\dd \bar{s} . \label{eq:brown-isometry}
\end{align}
The last equality uses symmetry. In particular, \(I_2\) is a bounded
linear map from symmetric \(L^2\) kernels to \(L^2(\Omega)\).

We set

$$
B_{x,s}(r,\bar{s})=f_{x}(s-r)f_{x}(s-\bar{s})
$$

Combining \eqref{eq:brown-ito-square} with \eqref{secondwienerchaos} we get 

$$
I_2(B_{x,s}) =
u_{xx}(x,s)^2-\E u_{xx}(x,s)^2
$$

We denote by 

$$
K_{x,t}(r,\bar{s})=\int_0^t B_{x,s}(r,\bar{s}) ds
$$

The bounded linear map \(I_2\) commutes with this time integral, so we get 
\begin{equation}     \label{eq:brown-centered}
I_2(K_{x,t})=\int_0^t I_2(B_{x,s})\dd s=\int_0^t \bigl(u_{xx}(x,s)^2-\E u_{xx}(x,s)^2\bigr)\dd s=Z_x(t)
\end{equation}

With this way of representing 
 $Z_x(t)$, it suffices to show that $I_2(K_{x,t})$ converges to  $M(t)=I_2(K_{0,t})$ in $L^2(\Omega, C([0,T])).$

For \(s\ne \bar{s}\) and \(x,y\ge0\), define

$$
 C_{xy}(s,\bar{s})=\int_0^{s\wedge \bar{s}} f_x(s-r)f_y(\bar{s}-r)\dd r;
 $$
for \(x,y>0\) it equals \(\Cov(u_{xx}(x,s),u_{xx}(y,\bar{s}))\) by \eqref{eq:joint-cov}.
 
 Suppose \(s< \bar{s}\) and put \(h=\bar{s}-s>0\).
With \(a=s-r\), we have \(\bar{s}-r=h+a\), so
\begin{align}
 C_{xy}(s,\bar{s})
 &\le \frac1{\Gamma(1/3)^2}\int_0^s a^{-2/3}(h+a)^{-2/3}\dd a \notag\\
 &=\frac{h^{-1/3}}{\Gamma(1/3)^2}
   \int_0^{s/h} b^{-2/3}(1+b)^{-2/3}\dd b
   \le C h^{-1/3}. \label{eq:brown-overlap}
\end{align}
In the first inequality we used \(0\le f_x\le f_0\) from \eqref{eq:brown-fdom}; the last inequality holds
because \(\int_0^\infty b^{-2/3}(1+b)^{-2/3}\dd b<\infty\).

The case \(\bar{s}<s\) follows by swapping \((x,s)\) and \((y,\bar{s})\), giving

\begin{equation} \label{boundforcovariances}
C_{xy}(s,\bar{s})^2\le C|s-\bar{s}|^{-2/3}. 
\end{equation}
We have 
\begin{equation}\label{expansionl2normKxtcovariances}
\begin{split}
 \|K_{x,t}\|_2^2
 &=\iint_{\R_+^2}K_{x,t}(r,\bar{r})^2\dd r\dd \bar{r}\\
 &=\iint_{\R_+^2}\int_0^t\int_0^t
 f_x(s-r)f_x(s-\bar{r})f_x(\bar{s}-r)f_x(\bar{s}-\bar{r})
 \dd \bar{s}\dd s\dd r\dd \bar{r}\\
 &=\int_0^t\int_0^t
 \left(\int_0^\infty f_x(s-r)f_x(\bar{s}-r)\dd r\right)
 \left(\int_0^\infty f_x(s-\bar{r})f_x(\bar{s}-\bar{r})\dd \bar{r}\right)
 \dd \bar{s}\dd s\\
 &=\int_0^t\int_0^t C_{xx}(s,\bar{s})^2\dd \bar{s}\dd s .
\end{split}
\end{equation}

Tonelli applies because the integrand is nonnegative.
Using \eqref{boundforcovariances},
\begin{align}
 \|K_{x,t}\|_2^2 \leq C\int_0^t\int_0^t |s-\bar{s}|^{-2/3}\dd \bar{s}\dd s
 &=2C\int_0^t\int_0^s (s-\bar{s})^{-2/3}\dd \bar{s}\dd s \notag\\
 &=2C\int_0^t 3s^{1/3}\dd s
 =\frac{9C}{2}t^{4/3}. \label{eq:brown-triangle}
\end{align}

In particular, \(K_{0,t}\in L^2(\R_+^2)\). 
Note that on the diagonal,
the integral defining \(K_{0,t}(r,r)\) can be infinite.

Since $K_{0,t} \in L^2(\R_+^2) $, $K_{0,t}<\infty$ almost everywhere.
Fix \(t\) and a pair \((r,\bar{s})\) such that \(K_{0,t}(r,\bar{s})<\infty\).
By \eqref{eq:brown-fdom},
\begin{align*} \label{fxinequality}
 f_x(s-r)f_x(s-\bar{s})&\longrightarrow f_0(s-r)f_0(s-\bar{s}),\\
 0\le f_x(s-r)f_x(s-\bar{s})&\le f_0(s-r)f_0(s-\bar{s}).
\end{align*}
The upper bound is integrable in \(s\in[0,t]\) because its integral
is \(K_{0,t}(r,\bar{s})\). Thus for almost every $(r,\bar{s})$ we have
\[
 K_{x,t}(r,\bar{s})=\int_0^t f_x(s-r)f_x(s-\bar{s})\dd s
 \longrightarrow \int_0^t f_0(s-r)f_0(s-\bar{s})\dd s=K_{0,t}(r,\bar{s}).
\]

The preceding bound implies \(0\le K_{0,t}-K_{x,t}\le K_{0,t}\), so
\(|K_{x,t}-K_{0,t}|^2\le K_{0,t}^2\). We already proved
\(\iint_{\R_+^2}K_{0,t}(r,\bar{r})^2\dd r\dd \bar{r}<\infty\). Therefore
\[
 \|K_{x,t}-K_{0,t}\|_2^2
 =\iint_{\R_+^2}|K_{x,t}(r,\bar{r})-K_{0,t}(r,\bar{r})|^2\dd r\dd \bar{r}
 \longrightarrow0.
\]

By \eqref{eq:brown-centered}, \(Z_x(t)=I_2(K_{x,t})\), and
\(M(t)=I_2(K_{0,t})\). Linearity gives
\[
 Z_x(t)-M(t)=I_2(K_{x,t})-I_2(K_{0,t})=I_2(K_{x,t}-K_{0,t}).
\]
Applying \eqref{eq:brown-isometry} to \(K_{x,t}-K_{0,t}\) gives
\begin{equation}\label{eq:brown-fixed}
 \E|Z_x(t)-M(t)|^2
 =2\|K_{x,t}-K_{0,t}\|_2^2\longrightarrow0
 \quad\text{for each fixed }t.
\end{equation}

Now we prove convergence in \(L^2(\Omega;C([0,T]))\).
We bound the increments of \(Z_x-M\) to pass from a finite time grid to
the supremum over \([0,T]\).
For \(0\le a<b\le T\), the kernel \(K_{x,b}-K_{x,a}\) is the time integral
over \([a,b]\). Similarly to \eqref{expansionl2normKxtcovariances} and \eqref{eq:brown-triangle} we obtain

\begin{equation}\label{eq:brown-kernel-inc}
 \|K_{x,b}-K_{x,a}\|_2^2
 =\int_a^b\int_a^b C_{xx}(s,w)^2\dd w\dd s
 \le C(b-a)^{4/3}\qquad(x\ge0).
\end{equation}

For every \(F\) in the second Wiener chaos, hypercontractivity
\cite[Cor.~2.8.14]{NP} gives
\begin{equation} \label{fouthmoment bound}
 \E|F|^4\le 81\bigl(\E|F|^2\bigr)^2 .
\end{equation}

Set \(E_x(t)=Z_x(t)-M(t)\). By \eqref{eq:brown-kernel-inc} and the triangle
inequality,
\[
 \|(K_{x,b}-K_{x,a})-(K_{0,b}-K_{0,a})\|_2
 \le C(b-a)^{2/3}.
\]
Therefore, applying \eqref{fouthmoment bound} we get 
\begin{equation}\label{eq:brown-fourth-inc}
 \E|E_x(b)-E_x(a)|^4\le C(b-a)^{8/3},\qquad
 \E|M(b)-M(a)|^4\le C(b-a)^{8/3}.
\end{equation}
The constants are uniform in \(x>0\). Kolmogorov's continuity criterion
applies since \(8/3>1\). For fixed \(x>0\), a continuous version of \(u_{xx}(x,t)\)
also follows from integration by parts,
\(u_{xx}(x,t)=\int_0^t f_x'(t-r)B_r\dd r\), using \(f_x(0)=B_0=0\). Thus the continuous version of \(Z_x\)
agrees with its integrated-square definition.

Let \(\mathcal D_n=\{jT2^{-n}:0\le j\le2^n\}\) be a dyadic grid and let \(L_{x,n}\)
be the largest absolute increment of \(E_x\) between adjacent points
of \(\mathcal D_n\). There are \(2^n\) such increments. By
\(\max_j |a_j|^4\le\sum_j |a_j|^4\) and \eqref{eq:brown-fourth-inc},
\begin{align}
 \|L_{x,n}\|_{L^2(\Omega)}
 &\le \|L_{x,n}\|_{L^4(\Omega)}
 \le \big[2^n C(T2^{-n})^{8/3}\big]^{1/4}\notag\\
 &= C T^{2/3}\,2^{(1-8/3)n/4}
 = C T^{2/3}\,2^{-5n/12}. \label{eq:brown-grid}
\end{align}

Now we pass from the grid to the whole interval.
For \(t\in[0,T]\), let \(t_n=T2^{-n}\lfloor 2^n t/T\rfloor\).
Then \(t_n\in\mathcal D_n\), \(t_n\to t\), and \(t_{n+1}-t_n\)
is either zero or \(T2^{-(n+1)}\). Telescoping from level \(m\) to level \(N\)
and then taking \(N\to\infty\) gives
\begin{align*}
 E_x(t_N)&=E_x(t_m)+\sum_{n=m+1}^N\big(E_x(t_n)-E_x(t_{n-1})\big),\\
 \sup_{t\le T}|E_x(t)|
 &\le \max_{r\in\mathcal D_m}|E_x(r)|+\sum_{n>m}L_{x,n}.
\end{align*}
By \eqref{eq:brown-grid}, the \(L^2(\Omega)\) norm of the second term is bounded by
\(CT^{2/3}\sum_{n>m}2^{-5n/12}\). For the first term and fixed \(m\),
\[
 \E\max_{r\in\mathcal D_m}|E_x(r)|^2
 \le \sum_{r\in\mathcal D_m}\E|E_x(r)|^2\longrightarrow0
 \qquad(x\downarrow0)
\]
by \eqref{eq:brown-fixed}. Hence
\begin{equation} \label{limitofEx}
 \limsup_{x\downarrow0}
 \left(\E\sup_{t\le T}|E_x(t)|^2\right)^{1/2}
 \le CT^{2/3}\sum_{n>m}2^{-5n/12}\longrightarrow0\qquad(m\to\infty).
\end{equation}

Combining \eqref{limitofEx}  with \eqref{deterministiccorrection} we obtain the convergence in $L^2(\Omega, C([0,T]))$, namely \eqref{eq:limit}.

Now we prove the quantitative fixed-time bound \eqref{eq:rate}.
Write \(d_x=f_0-f_x\ge0\). For \(v>0\) and \(\xi=x/(3v)^{1/3}\),
\begin{equation}\label{boundsofdx}
\begin{split}
 d_x(v)&=3^{1/3}v^{-2/3}\big(\Ai'(\xi)-\Ai'(0)\big),\\
 \Ai'(\xi)-\Ai'(0)&=\int_0^\xi a\Ai(a)\dd a\le C\xi^2,\\
 d_x(v)&\le \min\{f_0(v),Cx^2v^{-4/3}\}
     \le C\min\{v^{-2/3},x^2v^{-4/3}\}
\end{split}.
\end{equation} 
The two powers match at \(v=x^3\), so
\begin{align}
 \|d_x\|_1
 &\le C\left(\int_0^{x^3}v^{-2/3}\dd v
           +x^2\int_{x^3}^\infty v^{-4/3}\dd v\right)\notag\\
 &= C\big(3x+3x^2x^{-1}\big)\le Cx. \label{eq:brown-dL1}
\end{align}

For \(a=s-r\) and \(b=s-\bar{r}\),
\[
 f_0(a)f_0(b)-f_x(a)f_x(b)
 =d_x(a)f_0(b)+f_x(a)d_x(b)
 \le d_x(a)f_0(b)+f_0(a)d_x(b).
\]
Put \(A_{x,t}(r,\bar{r})=\int_0^t d_x(s-r)f_0(s-\bar{r})\dd s\).
On integrating the previous inequality,
\[
 0\le K_{0,t}(r,\bar{r})-K_{x,t}(r,\bar{r})\le A_{x,t}(r,\bar{r})+A_{x,t}(\bar{r},r),\qquad
 \|K_{0,t}-K_{x,t}\|_2^2\le4\|A_{x,t}\|_2^2 .
\]
Expanding \(\|A_{x,t}\|_2^2\) and applying Tonelli gives
\begin{align*}
 \|A_{x,t}\|_2^2
 &=\int_0^t\int_0^t D_{xx}(s,\bar{s})C_{00}(s,\bar{s})\dd \bar{s}\dd s\\
 \text{ where } D_{xx}(s,\bar{s})&=\int_0^{s\wedge \bar{s}}d_x(s-r)d_x(\bar{s}-r)\dd r,\quad{}
 C_{00}(s,\bar{s})=\int_0^{s\wedge \bar{s}}f_0(s-\bar{r})f_0(\bar{s}-\bar{r})\dd \bar{r}. 
\end{align*}
Let \(h=|s-\bar{s}|>0\). Since \(d_x\le f_0\), \eqref{eq:brown-overlap} yields
\(D_{xx}(s,\bar{s})\le Ch^{-1/3}\).  \\

For a different estimate, using the
\(x^2v^{-4/3}\) bound of \eqref{boundsofdx},  $d_x(a+h) \leq d_x(h)$, and \eqref{eq:brown-dL1} we get 
\[
 D_{xx}(s,\bar{s})\le\int_0^\infty d_x(a)d_x(a+h)\dd a
 \le  \int_0^\infty d_x(a)d_x(h) \dd a \le Cx^2h^{-4/3}\int_0^\infty d_x(a)\dd a
 \le Cx^3h^{-4/3}.
\]
Multiplying the smaller of these bounds by \(C_{00}(s,\bar{s})\le Ch^{-1/3}\) from \eqref{eq:brown-overlap}
\begin{align*}
 \|A_{x,t}\|_2^2
 &\le 2C\int_0^t(t-h)\min\{h^{-2/3},x^3h^{-5/3}\}\dd h\\
 &\le Ct\left(\int_0^{x^3}h^{-2/3}\dd h+
                   x^3\int_{x^3}^\infty h^{-5/3}\dd h\right)\\
 &=Ct\left(3x+\tfrac32 x^3x^{-2}\right)\le Cxt .
\end{align*}
Finally,
\[
 \E|Z_x(t)-M(t)|^2=2\|K_{x,t}-K_{0,t}\|_2^2\le 8\|A_{x,t}\|_2^2 \leq Cxt ,
\]
which proves \eqref{eq:rate}.

Finally, \(K_{0,t}>0\) on \((0,t)^2\), so \(M(t)=I_2(K_{0,t})\) is a nonzero
element of the second Wiener chaos and hence non-Gaussian \cite[Sec.~2.7]{NP}.

A short calculation gives the covariance structure of the limit \(M(t)\):
\begin{align*}
 \Cov(M(t),M(\bar{t}))&=2\int_0^t\int_0^{\bar{t}} C_{00}(s,\bar{s})^2\dd \bar{s}\dd s,\\
 C_{00}(s,\bar{s})&=\frac{(\bar{s}-s)^{-1/3}}{\Gamma(1/3)^2}
                   \int_0^{s/\bar{s}} r^{-2/3}(1-r)^{-2/3}\dd r
 \qquad (0<s<\bar{s}),
\end{align*}
and \(C_{00}(s,\bar{s})=C_{00}(\bar{s},s)\).

\end{proof}

\begin{remark}
For a conservation law \(u_t+\partial_xJ=0\) with Brownian
boundary data, the general question is whether
\[
 Q_x(t)=\int_0^t
 \bigl(J(x,s)^2-\mathbb E[J(x,s)^2]\bigr)\,\mathrm{d}s
\]
converges as \(x\downarrow0\). The heat equation and the linearized
KdV equation are two instances, with fluxes \(J=-u_x\) and
\(J=u_{xx}\), respectively. 

For an equation of spatial order \(m\), the corresponding flux is
proportional to \(\partial_x^{m-1}u\). In this family of boundary
problems, third order is the highest integer order for which centering
alone gives convergence of \(Q_x\).

For the fourth-order equation \(u_t+u_{xxxx}=0\) with zero initial
data, \(u(0,t)=B_t\), and \(u_x(0,t)=0\), the flux is \(J=u_{xxx}\).
At each fixed \(t>0\),
\[
 \|Q_x(t)\|_{L^2(\Omega)}^2
 =\operatorname{Var}(Q_x(t))
 \sim c_t\log(1/x), \qquad c_t>0.
\]
Thus \(Q_x(t)\) does not converge in \(L^2(\Omega)\). With the additional
normalization \(1/\sqrt{\log(1/x)}\), the process \(Q_x\) converges
in law to a scaled Brownian motion.

\end{remark}

\paragraph{Declaration of AI assistance.}
The discussions that led to this work began at the Panhellenic Conference in Mathematical Analysis in Athens in December 2025. We also acknowledge occasional helpful exchanges lately with Claude (Anthropic) and ChatGPT (OpenAI) during the preparation of the manuscript.

\paragraph{Acknowledgments.} AC is supported by JST [Moonshot R\&D][Grant Number JPMJMS25A5].

AS was supported by the Deutsche Forschungsgemeinschaft (DFG, German Research Foundation) under Germany's Excellence Strategy EXC 2044/2 –390685587, Mathematics Münster: Dynamics–Geometry–Structure and by Reed College startup funds.

\end{document}